\documentclass[10pt]{amsart}
\usepackage{mathrsfs,amssymb,mathtools}
\usepackage[colorlinks=true,linkcolor=blue,citecolor=blue,urlcolor=blue]{hyperref}
\usepackage{etoolbox}
\makeatletter
\patchcmd{\@maketitle}{\global\topskip42\p@}{\global\topskip18\p@}{}{\PackageWarningNoLine{corona}{Title spacing patch not applied; using the class default}}
\makeatother
\newtheorem{theorem}{Theorem}[section]

\newtheorem{lemma}[theorem]{Lemma}

\theoremstyle{definition}
\newtheorem{definition}[theorem]{Definition}
\newtheorem{remark}[theorem]{Remark}
\newtheorem*{remark*}{Remark}
\numberwithin{equation}{section}
\newcommand{\R}{\mathbb R}
\newcommand{\C}{\mathbb C}
\newcommand{\Hh}{\mathbb H}
\newcommand{\Oa}{\mathbb O}
\newcommand{\B}{\mathbb B}
\newcommand{\D}{\mathbb D}
\newcommand{\Sph}{\mathbb S}
\newcommand{\Aa}{\mathbb A}
\newcommand{\Ac}{\mathbb A_{\mathbb C}}
\newcommand{\SR}{\mathcal{SR}}
\newcommand{\ii}{\mathrm i}
\newcommand{\Id}{\operatorname{Id}}
\newcommand{\lammin}{\lambda_{\min}}
\newcommand{\lammax}{\lambda_{\max}}
\newcommand{\cF}{\mathcal L_F}
\newcommand{\norm}[1]{\|#1\|}
\begin{document}

\title[The corona problem over real alternative division algebras]{The corona problem for slice regular functions over real alternative division algebras}
\author[Z. Xu]{Zhenghua Xu}
\thanks{This work was partially supported by the Fundamental Research Funds for the Central Universities (No.~JZ2025HGTG0250).}
\begin{abstract}
The corona problem has recently been solved for slice regular functions over quaternions and, under a determinant condition, for slice monogenic functions over Clifford algebras. In this paper, we study the corona problem over a finite-dimensional real alternative division algebra $\Aa$, including the nonassociative case of octonions. Several new phenomena arise in the nonassociative setting. In particular, we show that the usual corona condition fails to ensure the existence of slice regular solutions to the B\'ezout equation over octonions.

To overcome this obstruction, we introduce two equivalent corona conditions given by positive lower bounds for $\sum_j|a\cdot f_j|^2$ and $\sum_j|f_j\cdot a|^2$, respectively, uniformly on $\B$ and over $|a|=1$, where $f_1,\ldots,f_m$ are in the space $H^\infty(\B)$ of bounded slice regular functions on the unit ball $\B$ of $\Aa$. Through the spectral analysis of left multiplication operators, we prove that each condition is equivalent to the solvability of the general B\'ezout equation $\sum_j f_j\cdot g_j=h$ with $g_j\in H^\infty(\B)$ for every $h\in H^\infty(\B)$. In the complex and quaternionic cases, it suffices to choose any single $a\in\partial\B$ in either corona condition, and solvability for $h=1$ suffices. Over octonions, neither a fixed finite subset of $\partial\B$ nor $h=1$ alone suffices. The solution estimates are independent of the number of generators, and the results extend to countable families with uniformly bounded sums of squared moduli.
\end{abstract}
\maketitle

\section{Introduction}

In 1962, Carleson \cite{Carleson} established the following corona theorem.
\begin{theorem}[Corona theorem]\label{thm:classical}
Let $0<\delta<1$ and let $f_1,\ldots,f_m\in H^\infty(\D)$ satisfy the corona condition
\begin{equation}\label{eq:classical-corona}
\delta^2\leq\sum_{j=1}^m|f_j(z)|^2\leq1,\qquad z\in\D.
\end{equation}
Then there exist $g_1,\ldots,g_m\in H^\infty(\D)$ such that $\sum_{j=1}^m f_jg_j=1$.
\end{theorem}
Theorem~\ref{thm:classical} states that $f_1,\ldots,f_m\in H^\infty(\D)$ generate the whole algebra $H^\infty(\D)$ as an ideal if and only if $\inf_{z\in\D}\sum_{j=1}^m|f_j(z)|^2>0$. For the matrix corona problem and related results, see e.g. \cite{Andersson1989,Treil2004,TW,TW2009,Trent2002,TrentZhang2006}.  For the history of the corona problem and its connections with operator theory, function theory and geometry, we refer to \cite{DouglasEtAl,Garnett}.

As a generalization of holomorphic functions of one complex variable, the theory of slice regular functions of one quaternionic variable was introduced in 2006 by Gentili and Struppa \cite{GS2006,GS2007} and subsequently extended to Clifford algebras by Colombo, Sabadini and Struppa \cite{CSS2009} and to the octonions by Gentili and Struppa \cite{GS2010}. Based  on the well-known Fueter's construction, Ghiloni and Perotti \cite{GP} unified and extended these theories to real alternative algebras.

Unlike in the complex case, the pointwise product of two quaternionic slice regular functions is not necessarily slice regular. For slice regular functions $f$ and $g$ on the open unit ball $\B_{\Hh}$ of quaternions $\Hh$, the slice product, denoted by $\cdot$, is given by
$$ (f\cdot g)(x)=\begin{cases}f(x)g(f(x)^{-1}xf(x)),&f(x)\ne0,\\0,&f(x)=0.\end{cases} $$
In slice analysis, Gentili, Sarfatti and Struppa \cite{GSS} proved that finitely many quaternionic slice regular functions without common zeros on an axially symmetric slice domain generate the entire ring of slice regular functions on that domain.
Let $H^\infty(\B_{\Hh})$ denote the algebra of bounded slice regular functions on $\B_{\Hh}$, endowed with the supremum norm. For $H^\infty(\B_{\Hh})$, Colombo, Pozzi, Sabadini and Wick \cite[Theorem 1.2]{CPSW} established the following quaternionic counterpart of Theorem~\ref{thm:classical}.

\begin{theorem}\label{thm:CPSW}
Let $0<\delta<1$ and $f_1,\ldots,f_m\in H^\infty(\B_{\Hh})$ satisfy
\begin{equation}\label{eq:quaternionic-corona}
\delta^2\leq\sum_{j=1}^m|f_j(x)|^2\leq1,\qquad x\in\B_{\Hh}.
\end{equation}
Then there exist $g_1,\ldots,g_m\in H^\infty(\B_{\Hh})$ such that
\begin{equation}\label{eq:quaternionic-bezout}
\sum_{j=1}^m f_j\cdot g_j=1
\end{equation}
and $\max_{1\leq j\leq m}\norm{g_j}_\infty\leq C(\delta,m)$, where $C(\delta,m)$ depends only on $\delta$ and $m$.
\end{theorem}

The proof of Theorem~\ref{thm:CPSW} given in \cite{CPSW} is based on the reduction of the quaternionic B\'ezout equation to a system of complex B\'ezout equations and an adaptation of Wolff's proof of the classical corona theorem (see \cite{Gamelin} or \cite[Chapter VIII]{Garnett}). In \cite[Theorem 6.6]{CPSWmatrix}, the same authors used a matrix representation of the slice product, the matrix corona theorem and a symmetrization argument to treat slice monogenic functions over Clifford algebras. In addition to the usual corona condition, their theorem assumes that $\det(F(z)F(z)^*)\geq\delta^2$ on a fixed complex slice of the unit ball, where $F$ is the block row formed by the matrix representations of the generators. Lin, Lu and Zu \cite[Theorem 1.1]{LLZ} used a $2\times 2$ complex matrix realization of the quaternionic slice product and the matrix corona theorem of Treil and Wick \cite[Theorem 0.1]{TW} to treat finite and countable families of generators, with estimates independent of the number of generators.  For the related Wolff-type ideal problem for quaternionic slice regular functions, see \cite{XYY}.

All these results were established in the setting of associative algebras. A natural question is whether these results and methods extend to non-associative algebras, such as the octonions. Unlike the quaternionic and Clifford algebras, the octonions admit no faithful matrix representation preserving multiplication, since matrix multiplication is associative. More importantly, condition \eqref{eq:quaternionic-corona} is not sufficient for the solvability of \eqref{eq:quaternionic-bezout} over the octonions, even for two slice regular polynomials of degree one (see Theorem~\ref{thm:counterexample}).

In this paper, we consider the corona problem in a unified approach over finite-dimensional real alternative division algebras. By Zorn's theorem (see \cite[Theorem 2]{Baez}), these algebras are, up to isomorphism, $\R,\C,\Hh$ and $\Oa$. We exclude $\R$ since it has no imaginary units and hence take $\Aa\in\{\C,\Hh,\Oa\}$. For related developments in slice analysis over octonions, see e.g. \cite{GPV,GPS2022,GPS,JRS,Wang,XS}.

Denote the open unit ball of $\Aa$ by $\B=\B_{\Aa}$. Denote the space of slice regular functions on $\B$ by $\SR(\B)$, its bounded subspace by $H^\infty(\B)$, and the slice product by $\cdot$ (cf. \cite{Xu}). For $h\in H^\infty(\B)$, set $\norm{h}_\infty=\sup_{x\in\B}|h(x)|$. Fix  $m\in \mathbb{N}$ and let $\Lambda=\{1,\ldots,m\}$ or $\Lambda=\mathbb N$. For a family $f=(f_j)_{j\in\Lambda}$ in $H^\infty(\B)$, set
$$\norm{f}_{\infty,2}:=\sup_{x\in\B}\bigg(\sum_{j\in\Lambda}|f_j(x)|^2\bigg)^{1/2}.$$

The usual corona condition is
\begin{equation}\label{eq:usual}
\delta^2\leq\sum_{j\in\Lambda}|f_j(x)|^2\leq 1,\qquad x\in\B,
\end{equation}
where $0<\delta<1$. When $\Aa=\Hh$ and $\Lambda=\{1,\ldots,m\}$, condition \eqref{eq:usual} coincides with \eqref{eq:quaternionic-corona}. The following theorem shows that this condition is not sufficient in the octonionic setting.

\begin{theorem}\label{thm:counterexample}
There exist two slice regular polynomials of degree one $f_1,f_2$ on $\B_{\Oa}$ and a constant $0<\delta<1$ satisfying \eqref{eq:usual} with $\Aa=\Oa$ such that  the B\'ezout equation $f_1\cdot g_1+f_2\cdot g_2=1$ has no solution with $g_1,g_2\in\SR(\B_{\Oa})$.
\end{theorem}

For the slice product $\cdot$ over $\Aa$, we refer to Section~\ref{sec:preliminaries}. The relations between pointwise products and slice products studied in \cite[Proposition 3.6]{XuRen} for quaternions and in \cite[Lemma 3.1]{Xu} for octonions suggest considering slice products with constant elements of norm one. To formulate the corona theorem over $\Aa$, we replace \eqref{eq:usual} by the condition
\begin{equation}\label{eq:corona}
\delta^2\leq\sum_{j\in\Lambda}|(a\cdot f_j)(x)|^2\leq 1,\qquad x\in\B,\quad a\in\partial\B.
\end{equation}
Now we can state the main result of this paper as follows.
\begin{theorem}[Corona theorem for real alternative division algebras]\label{thm:main}
Let $\Aa\in\{\C,\Hh,\Oa\}$, $d=\dim_{\R}\Aa$, $\B=\B_{\Aa}$ and $f=(f_j)_{j\in\Lambda}$ with $f_j\in H^\infty(\B)$ and $\norm{f}_{\infty,2}<\infty$. The following statements are equivalent:
\par\nopagebreak[4]\noindent\textup{(i)} There exists $\delta>0$ such that
$$\sum_{j\in\Lambda}|(a\cdot f_j)(x)|^2\geq\delta^2,\qquad x\in\B,\quad a\in\partial\B.$$
\par\noindent\textup{(ii)} There exists $\delta>0$ such that
$$\sum_{j\in\Lambda}|(f_j\cdot a)(x)|^2\geq\delta^2,\qquad x\in\B,\quad a\in\partial\B.$$
\par\noindent\textup{(iii)} For every $h\in H^\infty(\B)$, there exists $g=(g_j)_{j\in\Lambda}$ with $g_j\in H^\infty(\B)$ and $\norm{g}_{\infty,2}<\infty$ satisfying the general  B\'ezout equation
\begin{equation}\label{eq:bezout}
\sum_{j\in\Lambda}f_j\cdot g_j=h.
\end{equation}
\par\noindent\textup{(iv)} For every $b\in\Aa$, there exists $g=(g_j)_{j\in\Lambda}$ with $g_j\in H^\infty(\B)$ and $\norm{g}_{\infty,2}<\infty$ such that
$$\sum_{j\in\Lambda}f_j\cdot g_j=b.$$
\par
If \eqref{eq:corona} holds with $0<\delta<1$, then for every $h\in H^\infty(\B)$, there exists a solution $g$ to \eqref{eq:bezout} satisfying
\begin{equation}\label{eq:mainestimate}
\norm{g}_{\infty,2}\leq K_d(\delta)\norm{h}_\infty,
\end{equation}
where
$$K_d(\delta)=\sqrt{2}\bigg(\frac{\kappa}{\delta_0^{d+1}}\log\frac{1}{\delta_0^{2d}}+\frac{1}{\delta_0}\bigg),$$
with $\delta_0=\min\{\delta,e^{-1/2}\}$ and $\kappa=\sqrt{1+e^2}+\sqrt{e}+\sqrt{2}e$.  If $\Lambda=\mathbb N$, the series in \eqref{eq:bezout} converges absolutely and uniformly on compact subsets of $\B$.
\end{theorem}
\begin{remark*}
To prove Theorem~\ref{thm:main}, we first establish the equivalence of (i) and (ii) through the spectral analysis of left multiplication operators on the complexification $\Ac=\Aa\otimes_{\R}\C$. In proving (i)$\Rightarrow$(iii), unlike the approaches based on matrix representations of the slice product in \cite{CPSWmatrix,LLZ}, we work directly with left multiplication operators. The existence of solutions with norm estimates then follows from the matrix corona theorem of Treil and Wick \cite[Theorem 0.1]{TW}.
\end{remark*}

\begin{remark*}
When $\Aa\in\{\C,\Hh\}$, a solution $g$ to \eqref{eq:bezout} with $h=1$ and $\norm{g}_{\infty,2}<\infty$ yields a solution $(g_j\cdot h)_{j\in\Lambda}$ in (iii) for every $h\in H^\infty(\B)$. This implication fails for octonions, even for two slice regular polynomials of degree one (see Remark~\ref{rem:octonionic-one}). Moreover, to verify either condition in (i) and (ii) of Theorem~\ref{thm:main}, it suffices to choose any single $a\in\partial\B$ when $\Aa\in\{\C,\Hh\}$, whereas no fixed finite subset of $\partial\B$ suffices when $\Aa=\Oa$ (see Remark~\ref{rem:finite-tests}).\end{remark*}

\begin{remark}\label{rem:usual-corona}
Let $f\in H^\infty(\B)$, $x\in\B$ and $a\in\partial\B$. When $\Aa=\C$, slice regularity is  holomorphy and the slice product is pointwise multiplication:
$$(a\cdot f)(x)=(f\cdot a)(x)=af(x).$$
Therefore, conditions \eqref{eq:usual} and \eqref{eq:corona} coincide, and hence Theorem~\ref{thm:main} recovers Theorem~\ref{thm:classical}.

When $\Aa=\Hh$, we have
$$(a\cdot f)(x)=af(a^{-1}xa),\qquad (f\cdot a)(x)=f(x)a.$$
Since $|ab|=|a||b|$ and $a^{-1}\B a=\B$ for $a\in\partial\B$, conditions \eqref{eq:usual} and \eqref{eq:corona} are equivalent. Theorem~\ref{thm:main} yields the quaternionic corona theorem with the bound $K_4(\delta)$.
\end{remark}

The following theorem recovers Theorem~\ref{thm:CPSW} with the sharper bound of \cite[Theorem 1.1]{LLZ}.

\begin{theorem}[Corona theorem for quaternions]\label{cor:H}
Let $f=(f_j)_{j\in\Lambda}$ with $f_j\in H^\infty(\B_{\Hh})$ and $\norm{f}_{\infty,2}\leq1$. The following statements are equivalent:
\par\nopagebreak[4]\noindent\textup{(i)} There exists $0<\delta<1$ such that
$$\delta^2\leq\sum_{j\in\Lambda}|f_j(x)|^2\leq1,\qquad x\in\B_{\Hh}.$$
\par\noindent\textup{(ii)} There exists $g=(g_j)_{j\in\Lambda}$ with $g_j\in H^\infty(\B_{\Hh})$ and $\norm{g}_{\infty,2}<\infty$ such that
$$\sum_{j\in\Lambda}f_j\cdot g_j=1.$$
\par\noindent\textup{(iii)} For every $h\in H^\infty(\B_{\Hh})$, there exists $g=(g_j)_{j\in\Lambda}$ with $g_j\in H^\infty(\B_{\Hh})$ and $\norm{g}_{\infty,2}<\infty$ such that
$$\sum_{j\in\Lambda}f_j\cdot g_j=h.$$
\par
Moreover, if \textup{(i)} holds, then there exists a solution $g$ in \textup{(ii)} satisfying
$$\norm{g}_{\infty,2}\leq K_{\Hh}(\delta),$$
where
$$K_{\Hh}(\delta)=\sqrt{2}\bigg(\frac{\kappa}{\delta_0^3}\log\frac{1}{\delta_0^4}+\frac{1}{\delta_0}\bigg),$$
with $\delta_0$ and $\kappa$ as in Theorem~\ref{thm:main}. For every $h\in H^\infty(\B_{\Hh})$, $(g_j\cdot h)_{j\in\Lambda}$ is a solution in \textup{(iii)} satisfying
$$\norm{(g_j\cdot h)_{j\in\Lambda}}_{\infty,2}\leq K_{\Hh}(\delta)\norm{h}_\infty.$$
If $\Lambda=\mathbb N$, the series in \textup{(ii)} and \textup{(iii)} converge absolutely and uniformly on compact subsets of $\B_{\Hh}$.
\end{theorem}

\begin{remark*}
As $\delta\to0^+$, $K_4(\delta)=O(\delta^{-5}\log(1/\delta))$, whereas $K_{\Hh}(\delta)=O(\delta^{-3}\log(1/\delta))$. The bound $K_{\Hh}(\delta)$ coincides with the bound in \cite[Theorem 1.1]{LLZ}. In \cite{LLZ}, the authors fixed a complex slice and used the splitting lemma to represent quaternionic slice regular functions by $2\times2$ complex matrix-valued holomorphic functions, so that the slice product corresponds to matrix multiplication. In contrast, the proof of Theorem~\ref{cor:H} is based on the spectral analysis of left multiplication operators associated with stem functions and an orthogonal decomposition of $\Hh\otimes_{\R}\C$ induced by a right multiplication operator. This operator-theoretic approach also provides a possible way to study the corona problem for operator-valued slice monogenic functions on Clifford modules.
\end{remark*}

\begin{remark}\label{rem:quaternionic-left}
For $m=1$, a left or right slice inverse is a two-sided slice inverse by the identity principle applied on $(-1,1)$. For $m\geq2$, condition \eqref{eq:quaternionic-corona} does not in general ensure the solvability of $\sum_{j=1}^m g_j\cdot f_j=1$, even in $\SR(\B_{\Hh})$.

To see this, fix $0<t<1$ and set $f_1(x)=x-ti$ and $f_2(x)=xj+tk=(x+ti)j$, where $i,j,k$ are the standard quaternionic imaginary units. Then
$$|f_1(x)|^2+|f_2(x)|^2=2(|x|^2+t^2),\qquad x\in\B_{\Hh}.$$
Thus $f_1$ and $f_2$ satisfy \eqref{eq:quaternionic-corona} after division by $\sqrt{2(1+t^2)}$, with $\delta=t/\sqrt{1+t^2}$. Moreover,
$$f_1\cdot\frac{i}{2t}-f_2\cdot\frac{k}{2t}=1.$$
On the other hand, since $f_2=j\cdot f_1$, the equation $g_1\cdot f_1+g_2\cdot f_2=1$ would imply
$$(g_1+g_2\cdot j)\cdot f_1=1.$$
By the case $m=1$, we would have $f_1\cdot(g_1+g_2\cdot j)=1$, which is impossible by the slice product formula at $x=ti$, since $f_1(ti)=0$.   For $m>2$, one may take $f_3=\cdots=f_m=0$.
\end{remark}

The rest of the paper is organized as follows. In Section 2, we recall the basic properties of real alternative division algebras and slice regular functions and establish several norm estimates. In Section 3, we prove Theorems~\ref{thm:main} and \ref{cor:H}. In Section 4, we prove Theorem~\ref{thm:counterexample} and discuss the corona conditions over octonions.
\section{Preliminaries}\label{sec:preliminaries}

In this section, we recall the necessary definitions and properties of finite-dimensional real alternative division algebras and slice regular functions from \cite{GP,GPS}.

\subsection{Division algebras}
Let $\Aa\in\{\C,\Hh,\Oa\}$ and $d=\dim_{\R}\Aa\in\{2,4,8\}$. For $a\in\Aa$, denote its conjugate by $\bar a$ and its Euclidean norm by $|a|=\sqrt{a\bar a}$. The norm is multiplicative, i.e.,
\begin{equation}\label{eq:normmultiplicativity}
|ab|=|a||b|,\qquad a,b\in\Aa.
\end{equation}
 Moreover, $\Aa$ is alternative, i.e., $(ab)c=a(bc)$ whenever two of $a,b,c\in\Aa$ coincide. By Artin's theorem, the subalgebra generated by any two elements of $\Aa$ is associative. For the basic properties of alternative algebras, see \cite{Baez,Okubo}.

The Cayley--Dickson construction gives
$$\C=\R+i\R,\qquad \Hh=\C+j\C,\qquad \Oa=\Hh+\ell\Hh,$$
where $i,j,k=ij$ are the standard quaternionic imaginary units and $\ell$ is a unit perpendicular to $\Hh$. The octonionic multiplication is given by
\begin{equation}\label{eq:CD}
(a+\ell b)(c+\ell d)=ac-d\bar b+\ell(\bar a d+cb),\qquad a,b,c,d\in\Hh.
\end{equation}
In particular, $b\ell=\ell\bar b$, $a(b\ell)=(ba)\ell$ and $(b\ell)a=(b\bar a)\ell$ for $a,b\in\Hh$.

Set
$$\Sph=\Sph_{\Aa}=\{I\in\Aa:I^2=-1\},\qquad \B=\{x\in\Aa:|x|<1\},\qquad \D=\{z\in\C:|z|<1\}.$$
Each $x\in\Aa$ can be written as $x=\alpha+\beta I$ with $\alpha,\beta\in\R$ and $I\in\Sph$. We denote the real Euclidean inner product on $\Aa$ by $\langle\cdot,\cdot\rangle$, so that $\langle a,b\rangle=\operatorname{Re}(a\bar b)$ for $a,b\in\Aa$. The complexification $\Ac=\Aa\otimes_{\R}\C$, with multiplication extended by complex bilinearity, is endowed with the norm $|a+\ii b|^2=|a|^2+|b|^2$, $a,b\in\Aa$, induced by the canonical Hermitian inner product.
Here $\ii=1\otimes i$ denotes the imaginary unit of the scalar field of $\Ac$, whereas $i=i\otimes 1$ denotes the imaginary unit of $\C\subseteq\Aa$. The conjugation on $\Aa$ is extended by complex linearity to $\Ac$, i.e., $\overline{a+\ii b}=\bar a+\ii\bar b$.

\subsection{Slice regular functions}

\begin{definition}
A function $F=F_1+\ii F_2:\D\to\Ac$ with $F_1,F_2:\D\to\Aa$ is called a \textit{stem function} if
$$F_1(\bar z)=F_1(z),\qquad F_2(\bar z)=-F_2(z),\qquad z\in\D.$$
Each stem function $F$ induces a (left) \textit{slice function} $f=\mathcal I(F):\B\to\Aa$ defined by
$$f(x)=F_1(z)+IF_2(z),\qquad x=\alpha+\beta I,\quad z=\alpha+\ii\beta,\quad I\in\Sph.$$
\end{definition}

In fact, the stem function $F$ is uniquely determined by $f$:
$$F_1(z)=\frac{1}{2}\big(f(\alpha+\beta I)+f(\alpha-\beta I)\big),\qquad F_2(z)=-\frac{I}{2}\big(f(\alpha+\beta I)-f(\alpha-\beta I)\big).$$

\begin{definition}
A $C^1$ stem function $F=F_1+\ii F_2:\D\to\Ac$ is called holomorphic if   $F_1$ and $F_2$ satisfy the Cauchy--Riemann equations
$$\frac{\partial F_1}{\partial\alpha}=\frac{\partial F_2}{\partial\beta},\qquad \frac{\partial F_1}{\partial\beta}=-\frac{\partial F_2}{\partial\alpha},\qquad z=\alpha+\ii\beta\in\D,$$
in which case the induced slice function $f=\mathcal I(F)$ is called (left) \textit{slice regular}.
\end{definition}

\begin{definition}
For slice functions $f=\mathcal I(F)$ and $g=\mathcal I(G)$, the \textit{slice product} is defined by $f\cdot g=\mathcal I(FG)$.
\end{definition}

In particular, for a constant $a\in\Aa$,
\begin{equation}\label{eq:constant}
(a\cdot f)(x)=aF_1(z)+I(aF_2(z)),\qquad (f\cdot a)(x)=F_1(z)a+I(F_2(z)a).
\end{equation}

Every $f\in\SR(\B)$ admits a power series expansion $f(x)=\sum_{n=0}^{\infty}x^na_n$ with $a_n\in\Aa$, converging absolutely and uniformly on compact subsets of $\B$. If $g(x)=\sum_{n=0}^{\infty}x^nb_n$ is another such function, the slice product is given by
\begin{equation}\label{eq:seriesproduct}
(f\cdot g)(x)=\sum_{n=0}^{\infty}x^n \Big(\sum_{k=0}^n a_kb_{n-k}\Big),\qquad x\in\B.
\end{equation}

For $f=\mathcal I(F)$, $z=\alpha+\ii\beta\in\D$ and $I\in\Sph$, by the parallelogram identity and $|IF_2(z)|=|F_2(z)|$, we have
\begin{align*}
|f(\alpha+\beta I)|^2+|f(\alpha-\beta I)|^2&=|F_1(z)+IF_2(z)|^2+|F_1(z)-IF_2(z)|^2\\
&=2|F_1(z)|^2+2|F_2(z)|^2\\
&=2|F(z)|^2.
\end{align*}
Hence
\begin{equation}\label{eq:stemnorm}
|F(z)|^2=\frac{1}{2}(|f(\alpha+\beta I)|^2+|f(\alpha-\beta I)|^2),\qquad I\in\Sph,
\end{equation}
which gives
\begin{equation}\label{eq:singlenorm}
\sup_{z\in\D}|F(z)|\leq\norm{f}_\infty\leq\sqrt{2}\sup_{z\in\D}|F(z)|.
\end{equation}
More generally, summing \eqref{eq:stemnorm} for $f_j=\mathcal I(F_j)$, $j\in\Lambda$, we obtain
\begin{equation}\label{eq:familynorm}
\sup_{z\in\D}\bigg(\sum_{j\in\Lambda}|F_j(z)|^2\bigg)^{1/2}\leq\norm{f}_{\infty,2}\leq\sqrt{2}\sup_{z\in\D}\bigg(\sum_{j\in\Lambda}|F_j(z)|^2\bigg)^{1/2}.
\end{equation}
For $U,V\in\Ac$, the complex-bilinear extension of the multiplication on $\Aa$ satisfies
\begin{equation}\label{eq:mulbound}
|UV|\leq\sqrt{2}|U||V|.
\end{equation}
Indeed, writing $U=u_1+\ii u_2$, $V=v_1+\ii v_2$ with $u_1,u_2,v_1,v_2\in\Aa$, we have
\begin{align*}
|UV|^2&=|u_1v_1-u_2v_2|^2+|u_1v_2+u_2v_1|^2\\
&\leq (|u_1||v_1|+|u_2||v_2|)^2+(|u_1||v_2|+|u_2||v_1|)^2\\
&\leq 2|U|^2|V|^2.
\end{align*}
For a complex Hilbert space $E$,  denote by $H^\infty(\D;E)$ the space of bounded holomorphic functions from $\D$ to $E$, with the supremum norm.

\begin{lemma}\label{lem:hol}
Let $F_j:\D\to\Ac$, $j\in\Lambda$, be holomorphic functions satisfying
$$\sup_{z\in\D}\sum_{j\in\Lambda}|F_j(z)|^2<\infty.$$
Then $F=(F_j)_{j\in\Lambda}\in H^\infty(\D;E_\Lambda)$, where $E_\Lambda:=\ell^2(\Lambda;\Ac)$, and for every $G=(G_j)_{j\in\Lambda}\in H^\infty(\D;E_\Lambda)$, the series $\sum_{j\in\Lambda}F_jG_j$ converges absolutely and uniformly on compact subsets of $\D$. If $F_j$ and $G_j$ are stem functions for every $j\in\Lambda$, then
$$\mathcal I\bigg(\sum_{j\in\Lambda}F_jG_j\bigg)=\sum_{j\in\Lambda}\mathcal I(F_j)\cdot\mathcal I(G_j),$$
where the series on the right converges absolutely and uniformly on compact subsets of $\B$.
\end{lemma}

\begin{proof}
Only the countable case requires proof. Fix $0<r<R<1$. By the Cauchy integral formula, we have for $j\in\Lambda$ and $|z|\leq r$,
$$F_j(z)=\int_0^{2\pi}\frac{Re^{\ii t}}{Re^{\ii t}-z}F_j(Re^{\ii t})\,\frac{dt}{2\pi}.$$
Since $|Re^{\ii t}-z|\geq R-r$, the Cauchy--Schwarz inequality gives
\begin{align*}
|F_j(z)|^2&\leq\frac{R^2}{(R-r)^2}\bigg(\int_0^{2\pi}|F_j(Re^{\ii t})|\,\frac{dt}{2\pi}\bigg)^2\\
&\leq\frac{R^2}{(R-r)^2}\int_0^{2\pi}|F_j(Re^{\ii t})|^2\,\frac{dt}{2\pi}.
\end{align*}
Taking the supremum over $|z|\leq r$, summing over $j\in\Lambda$ and applying Tonelli's theorem, we obtain
$$\sum_{j\in\Lambda}\sup_{|z|\leq r}|F_j(z)|^2\leq\frac{R^2}{(R-r)^2}\int_0^{2\pi}\sum_{j\in\Lambda}|F_j(Re^{\ii t})|^2\,\frac{dt}{2\pi}<\infty.$$
Consequently, $(F_1,\ldots,F_N,0,\ldots)$ converges to $F$ locally uniformly on $\D$ in $E_\Lambda$. By the hypothesis, $F\in H^\infty(\D;E_\Lambda)$. The same estimate holds for $G$. By \eqref{eq:mulbound} and the Cauchy--Schwarz inequality, we have
$$\sum_{j\in\Lambda}\sup_{|z|\leq r}|F_j(z)G_j(z)|\leq\sqrt{2}\bigg(\sum_{j\in\Lambda}\sup_{|z|\leq r}|F_j(z)|^2\bigg)^{1/2}\bigg(\sum_{j\in\Lambda}\sup_{|z|\leq r}|G_j(z)|^2\bigg)^{1/2}<\infty.$$

If $F_j$ and $G_j$ are stem functions for every $j\in\Lambda$, so is $\sum_{j\in\Lambda}F_jG_j$. By \eqref{eq:stemnorm}, we have
$$|\mathcal I(F_jG_j)(x)|\leq\sqrt{2}|F_j(z)G_j(z)|, \quad x=\alpha+\beta I, \ z=\alpha+\ii\beta.$$
 Since $|x|=|z|$, the slice product series converges absolutely and uniformly on compact subsets of $\B$. Hence, passing to the limit in the finite sums, we obtain
$$\mathcal I\bigg(\sum_{j\in\Lambda}F_jG_j\bigg)=\sum_{j\in\Lambda}\mathcal I(F_j)\cdot\mathcal I(G_j),$$
which completes the proof.
\end{proof}

\section{Left multiplication operators and the corona theorem}

For $a\in\Ac$, let $L_a$ and $R_a$ be the complex-linear operators on $\Ac$ defined by
$$L_ab=ab,\qquad R_ab=ba,\qquad b\in\Ac.$$
The superscript $*$ denotes the Hermitian adjoint.

\begin{lemma}\label{lem:adjoints}
For $a,b\in\Aa$, we have
\begin{align}
L_a^*=L_{\bar a},\qquad &L_a^*L_b+L_b^*L_a=2\langle a,b\rangle\Id_{\Ac},\label{eq:Lpolar}\\
R_a^*=R_{\bar a},\qquad &R_a^*R_b+R_b^*R_a=2\langle a,b\rangle\Id_{\Ac}.\label{eq:Rpolar}
\end{align}
In particular, for $u,v\in\Sph$ with $u\perp v$, we have
\begin{equation}\label{eq:anticommute}
L_u^2=L_v^2=-\Id_{\Ac},\qquad L_uL_v=-L_vL_u.
\end{equation}
\end{lemma}

\begin{proof}
We only prove \eqref{eq:Lpolar}. The proof of \eqref{eq:Rpolar} is similar. For $z=x+\ii y\in\Ac$ with $x,y\in\Aa$, we have
$$|L_az|^2=|ax|^2+|ay|^2=|a|^2(|x|^2+|y|^2)=|a|^2|z|^2.$$
Hence $L_a^*L_a=|a|^2\Id_{\Ac}$. By polarization, we have
\begin{align*}
L_a^*L_b+L_b^*L_a
&=L_{a+b}^*L_{a+b}-L_a^*L_a-L_b^*L_b\\
&=(|a+b|^2-|a|^2-|b|^2)\Id_{\Ac}\\
&=2\langle a,b\rangle\Id_{\Ac}.
\end{align*}
Taking $b=1$, we obtain
$$L_a^*=2\operatorname{Re}(a)\Id_{\Ac}-L_a=L_{\bar a}.$$

Let $u,v\in\Sph$ with $u\perp v$. Then it follows that $\bar u=-u$, $\bar v=-v$ and $|u|=|v|=1$, and then \eqref{eq:anticommute} follows from \eqref{eq:Lpolar}. The proof is complete.
\end{proof}

The next lemma follows by taking $p=\bar a$ and $J=I$ in \cite[Propositions 2.15 and 2.16]{GPS2022} and extending the resulting identities to $\Oa_{\C}$ by complex linearity.

\begin{lemma}
Let $\Aa=\Oa$, $a\in\partial\B$ and $I\in\Sph$. Then the following statements hold.
\begin{itemize}
\item[(i)] If $a\in\R+I\R$ or $a\in\operatorname{Im}\Oa$, then
\begin{equation}\label{eq:GPSleft}
L_a^*L_IL_a=L_{\bar aIa}.
\end{equation}

\item[(ii)] If $a\in\R+I\R$, then
\begin{equation}\label{eq:GPSright}
R_a^*L_IR_a=L_I.
\end{equation}

\item[(iii)] If $a\notin\R+I\R$ and $s\in\partial\B$ satisfies $s^2=\bar a$, then
\begin{equation}\label{eq:GPSmixed}
R_a^*L_IR_a=L_s^*L_{sI\bar s}L_s.
\end{equation}
\end{itemize}
\end{lemma}

\begin{lemma}\label{lem:planes}
Denote
\begin{equation*}
\begin{aligned}
E_1&=\{L_a^*L_b:a,b\in\partial\B,\ a\perp b\},\\
E_2&=\{L_a^*L_IL_a:a\in\partial\B,\ I\in\Sph\},\\
E_3&=\{R_a^*L_IR_a:a\in\partial\B,\ I\in\Sph\}.
\end{aligned}
\end{equation*}
Then $E_1=E_2=E_3$.
\end{lemma}\begin{proof}
If $\Aa=\C$ or $\Hh$, then by \eqref{eq:Lpolar}, \eqref{eq:Rpolar} and associativity, for $a,b\in\partial\B$ and $I\in\Sph$, we have
$$L_a^*L_b=L_{\bar ab},\qquad L_a^*L_IL_a=L_{\bar aIa},\qquad R_a^*L_IR_a=L_I.$$
Since $\{\bar aIa:I\in\Sph\}=\Sph$ for every $a\in\partial\B$, we obtain
$$E_2=E_3=\{L_I:I\in\Sph\}.$$
If $a\perp b$, then $|\bar ab|=1$ and $\operatorname{Re}(\bar ab)=\langle a,b\rangle=0$, so $\bar ab\in\Sph$. Hence $E_1\subseteq E_3$. Conversely, taking $a=1$ and $b=I$ in the definition of $E_1$ gives $E_3\subseteq E_1$. Therefore, $E_1=E_2=E_3$.

We now assume $\Aa=\Oa$.

\textit{$E_1\subseteq E_2$.} Let $a,b\in\partial\B$ with $a\perp b$. For $\varphi\in\R$, set
$$a_\varphi=a\cos\varphi+b\sin\varphi,\qquad b_\varphi=-a\sin\varphi+b\cos\varphi.$$
By \eqref{eq:Lpolar}, we have
$$L_a^*L_a=L_b^*L_b=\Id_{\Ac},\qquad L_b^*L_a=-L_a^*L_b,$$
and hence
$$L_{a_\varphi}^*L_{b_\varphi}=(\cos^2\varphi+\sin^2\varphi)L_a^*L_b=L_a^*L_b.$$
Choose $\varphi\in\R$ such that $\operatorname{Re}(a)\cos\varphi+\operatorname{Re}(b)\sin\varphi=0$. Then $a_\varphi\in\Sph$. Replacing $(a,b)$ by $(a_\varphi,b_\varphi)$, we may assume $a\in\Sph$.
 Write
$$b=\cos(2\theta)+u\sin(2\theta),\qquad \theta\in\R,\quad u\in\Sph,\quad u\perp a.$$
Set $s=\cos\theta+u\sin\theta\in\partial\B$. By \eqref{eq:Lpolar} and \eqref{eq:anticommute}, we have $L_s^*L_a=L_aL_s$ and $L_s^2=L_b$. Consequently,
$$L_s^*L_{-a}L_s=-L_aL_s^2=L_a^*L_b\in E_2.$$

\textit{$E_2\subseteq E_1$.} Let $s\in\partial\B$ and $I\in\Sph$. Write
$$s=\cos\theta+u\sin\theta,\qquad I=\alpha u+\beta v,$$
where $\theta,\alpha,\beta\in\R$, $\alpha^2+\beta^2=1$ and $u,v\in\Sph$ with $u\perp v$. By \eqref{eq:Lpolar} and \eqref{eq:anticommute}, we have
$$L_s^*L_IL_s=L_p+tL_vL_u,$$
where
$$p=\alpha u+\beta\cos(2\theta)v,\qquad t=\beta\sin(2\theta).$$
Set $r=|p|$, so that $r^2+t^2=1$. If $r>0$, set $a=-p/r$; if $r=0$, choose any $a\in\Sph\cap\operatorname{span}_{\R}\{u,v\}$. Write $a=u\cos\varphi+v\sin\varphi$ with $\varphi\in\R$ and set $q=-u\sin\varphi+v\cos\varphi$. By \eqref{eq:anticommute}, we have $L_aL_q=L_uL_v$. Set $b=r+tq$. Then $a,b\in\partial\B$ and $a\perp b$. Thus
$$L_a^*L_b=-rL_a-tL_aL_q=L_p+tL_vL_u=L_s^*L_IL_s\in E_1.$$

\textit{$E_3\subseteq E_2$.} Let $a\in\partial\B$ and $I\in\Sph$. If $a\in\R+I\R$, then by \eqref{eq:GPSright}, we have $R_a^*L_IR_a=L_I\in E_2$. Otherwise, choose $s\in\partial\B$ with $s^2=\bar a$. Since $sI\bar s\in\Sph$, by \eqref{eq:GPSmixed}, we have
$$R_a^*L_IR_a=L_s^*L_{sI\bar s}L_s\in E_2.$$

\textit{$E_2\subseteq E_3$.} Let $a\in\partial\B$ and $I\in\Sph$. If $a\in\R+I\R$ or $a\in\operatorname{Im}\Oa$, then by \eqref{eq:GPSleft}, we have $L_a^*L_IL_a=L_{\bar aIa}\in E_3$. Otherwise, set $p=a^2\in\partial\B$ and $J=\bar aIa\in\Sph$. Since $p=2\operatorname{Re}(a)a-1$ is nonreal, $p\in\R+J\R$ would imply $a\in\R+J\R$ and hence $I=aJ\bar a=J$, contrary to $a\notin\R+I\R$. Thus $\bar p\notin\R+J\R$. Applying \eqref{eq:GPSmixed} to $\bar p$ and $J$ with $s=a$, we obtain
$$R_{\bar p}^*L_JR_{\bar p}=L_a^*L_{aJ\bar a}L_a=L_a^*L_IL_a\in E_3.$$
The proof is complete.
\end{proof}

For a Hermitian operator $T$ on $\Ac$, denote by $\lammin(T)$ and $\lammax(T)$ its smallest and largest eigenvalues, respectively.

The following lemma is motivated by the proof of \cite[Lemma 3.1]{Xu}.

\begin{lemma}\label{lem:eigen}
Let $a_j,b_j\in\Aa$, $j\in\Lambda$, with $\sum_{j\in\Lambda}(|a_j|^2+|b_j|^2)<\infty$, and let
$$T=\sum_{j\in\Lambda}L_{a_j+\ii b_j}L_{a_j+\ii b_j}^*.$$
Then
\begin{align}
\lammin(T)&=\min_{\substack{a\in\partial\B\\ I\in\Sph}}\sum_{j\in\Lambda}|aa_j+I(ab_j)|^2=\min_{\substack{a\in\partial\B\\ I\in\Sph}}\sum_{j\in\Lambda}|a_ja+I(b_ja)|^2,\label{eq:min}\\
\lammax(T)&=\max_{\substack{a\in\partial\B\\ I\in\Sph}}\sum_{j\in\Lambda}|aa_j+I(ab_j)|^2=\max_{\substack{a\in\partial\B\\ I\in\Sph}}\sum_{j\in\Lambda}|a_ja+I(b_ja)|^2.\label{eq:max}
\end{align}
\end{lemma}
\begin{proof}
\textit{Step 1.} We first justify the convergence of the series defining $T$ and the existence of the extrema of $\sum_{j\in\Lambda}|a_j+Jb_j|^2$ on $E_k$, $k=1,2,3$. By \eqref{eq:mulbound}, we have
\begin{equation}\label{eq:Tconvergence}
\sum_{j\in\Lambda}\norm{L_{a_j+\ii b_j}L_{a_j+\ii b_j}^*}
=\sum_{j\in\Lambda}\norm{L_{a_j+\ii b_j}}^2
\leq 2\sum_{j\in\Lambda}(|a_j|^2+|b_j|^2)<\infty.
\end{equation}
Hence the series defining $T$ converges absolutely in operator norm. By \eqref{eq:Lpolar} and \eqref{eq:Rpolar}, $L_a$ and $R_a$ are unitary for $a\in\partial\B$, and hence each of $E_1,E_2,E_3$ consists of unitary operators. For $J\in E_1\cup E_2\cup E_3$ and $j\in\Lambda$, we have
$$|a_j+Jb_j|^2\leq 2(|a_j|^2+|b_j|^2).$$
Thus, by \eqref{eq:Tconvergence}, $\sum_{j\in\Lambda}|a_j+Jb_j|^2$ converges uniformly on $E_1\cup E_2\cup E_3$. Since $E_1,E_2,E_3$ are compact by definition, $\sum_{j\in\Lambda}|a_j+Jb_j|^2$ attains its minimum and maximum on each $E_k$, $k=1,2,3$.

\textit{Step 2.} We show that both the minimum and maximum of $\langle T\xi,\xi\rangle$ over all unit vectors $\xi\in\Ac$ are attained at vectors of the form $(u+\ii v)/\sqrt{2}$ with $u,v\in\partial\B$ and $u\perp v$.
Since $L_{a_j+\ii b_j}^*=L_{\bar a_j}-\ii L_{\bar b_j}$, by \eqref{eq:Lpolar}, we have
$$T=s\Id_{\Ac}+\ii K,\qquad s=\sum_{j\in\Lambda}(|a_j|^2+|b_j|^2),\qquad K=\sum_{j\in\Lambda}(L_{b_j}L_{a_j}^*-L_{a_j}L_{b_j}^*).$$
Each summand in $K$ has norm at most $2|a_j||b_j|$, so the series defining $K$ converges absolutely in operator norm. Clearly, $K^*=-K$ and $K(\Aa)\subseteq\Aa$.

For $x,y\in\Aa$, since $K^*=-K$, we have
$$\langle T(x+\ii y),x+\ii y\rangle=s(|x|^2+|y|^2)+2\langle Kx,y\rangle.$$
By the Cauchy--Schwarz inequality, we have
$$|2\langle Kx,y\rangle|\leq 2\norm{K}|x||y|\leq\norm{K}(|x|^2+|y|^2).$$
Thus $(s-\norm{K})\Id_{\Ac}\leq T\leq(s+\norm{K})\Id_{\Ac}$.

Since $K(\Aa)\subseteq\Aa$, for $x,y\in\Aa$, we have
\begin{align*}
|K(x+\ii y)|^2
=|Kx|^2+|Ky|^2\leq\norm{K|_{\Aa}}^2(|x|^2+|y|^2)=\norm{K|_{\Aa}}^2|x+\ii y|^2.
\end{align*}
Thus $\norm{K}\leq\norm{K|_{\Aa}}$. Since $\Aa\subseteq\Ac$, the reverse inequality also holds, and hence
$$\norm{K}=\norm{K|_{\Aa}}=\max_{u\in\partial\B}|Ku|.$$

Since $K^*=-K$, we have $Ku\perp u$ for all $u\in\Aa$. For $u\in\partial\B$, taking $v=Ku/|Ku|$ if $Ku\ne0$ and any $v\in\partial\B$ with $v\perp u$ if $Ku=0$, we obtain
$$\max_{\substack{v\in\partial\B\\v\perp u}}\langle Ku,v\rangle=|Ku|.$$
Consequently,
$$\max_{\substack{u,v\in\partial\B\\u\perp v}}\langle Ku,v\rangle=\norm{K}.$$
Replacing $v$ by $-v$, we obtain
$$\min_{\substack{u,v\in\partial\B\\u\perp v}}\langle Ku,v\rangle=-\norm{K}.$$
Thus, by taking $x=u/\sqrt{2}$ and $y=v/\sqrt{2}$, we see that the lower and upper bounds for $T$ are attained on unit vectors of the form $(u+\ii v)/\sqrt{2}$ with $u,v\in\partial\B$ and $u\perp v$. Hence
$$\lammin(T)=s-\norm{K},\qquad \lammax(T)=s+\norm{K}.$$

We next compute $\langle T\xi,\xi\rangle$ for $\xi=(u+\ii v)/\sqrt{2}$ with $u,v\in\partial\B$ and $u\perp v$. For $p,q\in\Aa$, by \eqref{eq:Lpolar} and $u\perp v$, we have
$$\langle\bar p u,\bar q v\rangle=-\langle\bar p v,\bar q u\rangle.$$
Thus, by \eqref{eq:normmultiplicativity}, we have
\begin{align*}
|L_{p+\ii q}^*\xi|^2
=\tfrac12|\bar p u+\bar q v|^2+\tfrac12|\bar p v-\bar q u|^2
=|\bar p u+\bar q v|^2=|\bar u p+\bar v q|^2.
\end{align*}
Consequently,
$$\langle T\xi,\xi\rangle=\sum_{j\in\Lambda}|L_{a_j+\ii b_j}^*\xi|^2=\sum_{j\in\Lambda}|\bar u a_j+\bar v b_j|^2.$$
Since the lower and upper bounds for $T$ are attained on unit vectors $(u+\ii v)/\sqrt{2}$ with $u,v\in\partial\B$ and $u\perp v$ and conjugation preserves orthonormal pairs in $\Aa$, we obtain
\begin{equation}\label{eq:extreme}
\lammin(T)=\min_{\substack{u,v\in\partial\B\\ u\perp v}}\sum_{j\in\Lambda}|ua_j+vb_j|^2,
\end{equation}
and similarly for $\lammax(T)$.

\textit{Step 3.} We now prove \eqref{eq:min} and \eqref{eq:max}. For $u,v,a\in\partial\B$ with $u\perp v$, $I\in\Sph$ and $j\in\Lambda$, by \eqref{eq:Lpolar} and \eqref{eq:Rpolar}, we have
\begin{align*}
|ua_j+vb_j|&=|a_j+L_u^*L_vb_j|,\\
|aa_j+I(ab_j)|&=|a_j+L_a^*L_IL_ab_j|,\\
|a_ja+I(b_ja)|&=|a_j+R_a^*L_IR_ab_j|.
\end{align*}
Thus, by \eqref{eq:extreme} and Lemma~\ref{lem:planes}, we obtain
\begin{align*}
\lammin(T)
&=\min_{J\in E_1}\sum_{j\in\Lambda}|a_j+Jb_j|^2\\
&=\min_{J\in E_2}\sum_{j\in\Lambda}|a_j+Jb_j|^2
=\min_{\substack{a\in\partial\B\\ I\in\Sph}}\sum_{j\in\Lambda}|aa_j+I(ab_j)|^2\\
&=\min_{J\in E_3}\sum_{j\in\Lambda}|a_j+Jb_j|^2
=\min_{\substack{a\in\partial\B\\ I\in\Sph}}\sum_{j\in\Lambda}|a_ja+I(b_ja)|^2,
\end{align*}
which proves \eqref{eq:min}. Similarly, we can prove  \eqref{eq:max}. The proof is complete.
\end{proof}

\begin{remark*}
The multiplicativity of the norm in $\Aa$, as expressed in \eqref{eq:normmultiplicativity}, plays an essential role in our approach to the corona problem. In particular, it is the basis for the polarization identities in Lemma~\ref{lem:adjoints}, the equality $E_1=E_2=E_3$ in Lemma~\ref{lem:planes} and the decomposition $T=s\Id_{\Ac}+\ii K$ in the proof of Lemma~\ref{lem:eigen}. Since the Euclidean norm is not multiplicative in general Clifford algebras, the arguments developed here do not extend directly to that setting. This is one of the reasons for restricting our attention to real alternative division algebras.
\end{remark*}

To apply the matrix corona theorem, we express the corona condition \eqref{eq:corona} in terms of an operator inequality.

Let $f=(f_j)_{j\in\Lambda}$ with $f_j=\mathcal I(F_j)\in H^\infty(\B)$ and $\norm{f}_{\infty,2}<\infty$, and write $F_j=F_{j,1}+\ii F_{j,2}$. By \eqref{eq:familynorm} and Lemma~\ref{lem:hol}, $F=(F_j)_{j\in\Lambda}$ is a bounded holomorphic $E_\Lambda$-valued function. For $z\in\D$, define
$$\cF(z):E_\Lambda\to\Ac,\qquad \cF(z)v=\sum_{j\in\Lambda}L_{F_j(z)}v_j,\qquad v=(v_j)_{j\in\Lambda}\in E_\Lambda.$$
By \eqref{eq:mulbound} and the Cauchy--Schwarz inequality, we have
$$\sum_{j\in\Lambda}|F_j(z)v_j|\leq\sqrt{2}\norm{F(z)}_{E_\Lambda}\norm{v}_{E_\Lambda}.$$
Thus $\cF(z)$ is well defined and $\norm{\cF(z)}\leq\sqrt{2}\norm{F(z)}_{E_\Lambda}$. Since $\cF$ is obtained from $F$ by a bounded complex linear map, $\cF$ is bounded and holomorphic. For $w\in\Ac$, we have
$$\cF(z)^*w=(L_{F_j(z)}^*w)_{j\in\Lambda},$$
and hence
$$\cF(z)\cF(z)^*=\sum_{j\in\Lambda}L_{F_j(z)}L_{F_j(z)}^*,$$
where the series converges absolutely in operator norm by \eqref{eq:Tconvergence}. By \eqref{eq:min} and \eqref{eq:max} with $a_j=F_{j,1}(z)$ and $b_j=F_{j,2}(z)$ for $j\in\Lambda$, together with \eqref{eq:constant}, it follows that \eqref{eq:corona} is equivalent to
\begin{equation}\label{eq:matrixcorona}
\delta^2\Id_{\Ac}\leq \cF(z)\cF(z)^*\leq\Id_{\Ac},\qquad z\in\D.
\end{equation}

We are now in a position to prove Theorems~\ref{thm:main} and \ref{cor:H}.

\begin{proof}[Proof of Theorem~\ref{thm:main}]
\textit{(i) $\Leftrightarrow$ (ii).} By \eqref{eq:constant} and \eqref{eq:min}, we have
\begin{align*}
\inf_{\substack{x\in\B\\a\in\partial\B}}\sum_{j\in\Lambda}|(a\cdot f_j)(x)|^2
=\inf_{z\in\D}\lammin(\cF(z)\cF(z)^*)=\inf_{\substack{x\in\B\\a\in\partial\B}}\sum_{j\in\Lambda}|(f_j\cdot a)(x)|^2.
\end{align*}

\textit{(i) $\Rightarrow$ (iii).} First assume \eqref{eq:corona} with $0<\delta<1$. Let $h=\mathcal I(H)\in H^\infty(\B)$. By \eqref{eq:singlenorm}, we have $H\in H^\infty(\D;\Ac)$. By \eqref{eq:matrixcorona} and \cite[Theorem 0.1]{TW} with $r=\dim_{\C}\Ac=d$, $\delta_0^2=\min\{\delta^2,1/e\}$ and $p=\infty$, there exists $U\in H^\infty(\D;E_\Lambda)$ such that
\begin{equation}\label{eq:solstem}
\cF(z)U(z)=H(z),\qquad \norm{U}_\infty\leq\frac{K_d(\delta)}{\sqrt{2}}\norm{H}_\infty.
\end{equation}

To obtain a solution of \eqref{eq:solstem} whose components are stem functions,   denote  the scalar conjugation on $\Ac$   by $\tau(u+\ii v)=u-\ii v$ for $u,v\in\Aa$, and extend $\tau$ componentwise to $E_\Lambda$. Let $F_j$ be the stem function inducing $f_j$, $j\in\Lambda$. Then $F_j(z)=\tau(F_j(\bar z))$ for $z\in\D$. Thus, for $z\in\D$ and $w=(w_j)_{j\in\Lambda}\in E_\Lambda$, we have
\begin{equation}\label{eq:scalar}
\cF(z)\tau w
=\sum_{j\in\Lambda}F_j(z)\tau(w_j)
=\tau\bigg(\sum_{j\in\Lambda}F_j(\bar z)w_j\bigg)
=\tau\big(\cF(\bar z)w\big).
\end{equation}
Since $\tau$ is a conjugate $\C$-linear isometry and $U$ is holomorphic, the function $z\mapsto\tau U(\bar z)$ is holomorphic. By \eqref{eq:scalar} and \eqref{eq:solstem}, we have
$$\cF(z)\tau U(\bar z)=\tau\big(\cF(\bar z)U(\bar z)\big)=\tau H(\bar z)=H(z),\qquad z\in\D.$$
Set
$$G(z)=\tfrac12\big(U(z)+\tau U(\bar z)\big).$$
Then $G=(G_j)_{j\in\Lambda}$ is holomorphic and satisfies
$$\cF(z)G(z)=H(z),\qquad \tau G(\bar z)=G(z),\qquad \norm{G}_\infty\leq\norm{U}_\infty.$$
Thus $G_j$ is a holomorphic stem function for each $j\in\Lambda$. Set $g_j=\mathcal I(G_j)$, $j\in\Lambda$. By Lemma~\ref{lem:hol}, we obtain \eqref{eq:bezout}, with absolute and uniform convergence on compact subsets of $\B$. By \eqref{eq:familynorm}, \eqref{eq:solstem} and \eqref{eq:singlenorm}, we have
$$\norm{g}_{\infty,2}\leq\sqrt{2}\norm{G}_\infty\leq K_d(\delta)\norm{H}_\infty\leq K_d(\delta)\norm{h}_\infty,$$
which proves \eqref{eq:mainestimate}.

Now assume (i). By \eqref{eq:constant} and \eqref{eq:min}, we have
$$\delta^2\Id_{\Ac}\leq\cF(z)\cF(z)^*,\qquad z\in\D.$$
Choose $M>\max\{\delta,\norm{\cF}_\infty\}$. Then
$$\frac{\delta^2}{M^2}\Id_{\Ac}\leq\frac{1}{M^2}\cF(z)\cF(z)^*\leq\Id_{\Ac},\qquad z\in\D.$$
By \eqref{eq:matrixcorona}, the family $(f_j/M)_{j\in\Lambda}$ satisfies \eqref{eq:corona} with $\delta/M$. Hence there exists $g=(g_j)_{j\in\Lambda}$ with $g_j\in H^\infty(\B)$ and $\norm{g}_{\infty,2}<\infty$ such that
$$\sum_{j\in\Lambda}(f_j/M)\cdot g_j=h.$$
Consequently,
$$\sum_{j\in\Lambda}f_j\cdot(g_j/M)=h,$$
which  proves (iii).

\textit{(iii) $\Rightarrow$ (iv).} Taking $h$ constant in (iii) gives (iv).

\textit{(iv) $\Rightarrow$ (i).} Assume (iv) and let $e_1,\ldots,e_d$ be a real orthonormal basis of $\Aa$. For each $k$, choose a solution $g^{(k)}$ for $b=e_k$ and write $g_j^{(k)}=\mathcal I(G_j^{(k)})$. By \eqref{eq:familynorm} and Lemma~\ref{lem:hol}, $G^{(k)}=(G_j^{(k)})_{j\in\Lambda}$ belongs to $H^\infty(\D;E_\Lambda)$ and $\mathcal I(\cF G^{(k)})=e_k$. Since $\mathcal I$ is injective, we have
$$\cF(z)G^{(k)}(z)=e_k,\qquad z\in\D,\quad k=1,\ldots,d.$$
Since $e_1,\ldots,e_d$ form a complex orthonormal basis of $\Ac$, define the $\C$-linear map $R(z):\Ac\to E_\Lambda$ by $R(z)e_k=G^{(k)}(z)$, $k=1,\ldots,d$. Since $d<\infty$ and $G^{(k)}\in H^\infty(\D;E_\Lambda)$ for $k=1,\ldots,d$, the operator-valued function $R$ is bounded and holomorphic. Moreover, $\cF(z)R(z)=\Id_{\Ac}$ for $z\in\D$.
Consequently,
$$\Id_{\Ac}=\cF(z)R(z)R(z)^*\cF(z)^*\leq\norm{R}_\infty^2\cF(z)\cF(z)^*,\qquad z\in\D.$$
By \eqref{eq:constant} and \eqref{eq:min}, it follows that (i) holds with $\delta=\norm{R}_\infty^{-1}$. The proof is complete.
\end{proof}

\begin{proof}[Proof of Theorem~\ref{cor:H}]
\textit{(i) $\Rightarrow$ (ii).} Assume (i). By Remark~\ref{rem:usual-corona}, condition \eqref{eq:corona} holds, and hence so does \eqref{eq:matrixcorona}. To obtain the bound $K_{\Hh}(\delta)$, we restrict the matrix corona problem from the four-dimensional complex space $\Hh_{\C}$ to a two-dimensional complex subspace. Define
$$P_\pm=\tfrac12(\Id_{\Hh_{\C}}\mp\ii R_i),\qquad V_\pm=P_\pm\Hh_{\C}.$$
Since $R_i^*=-R_i$ by \eqref{eq:Rpolar} and $R_i^2=-\Id_{\Hh_{\C}}$, the operators $P_\pm$ are complementary orthogonal projections. Moreover, $\tau P_+=P_-\tau$. Thus $\tau$ interchanges $V_+$ and $V_-$, and hence
$$\Hh_{\C}=V_+\oplus V_-,\qquad \dim_{\C}V_+=\dim_{\C}V_-=2.$$

By associativity, we have $L_{F_j(z)}R_i=R_iL_{F_j(z)}$ for $j\in\Lambda$ and $z\in\D$. Thus $\cF(z)$ maps $\ell^2(\Lambda;V_\pm)$ into $V_\pm$. Define
$$\mathcal L_+(z)=\cF(z)|_{\ell^2(\Lambda;V_+)}:\ell^2(\Lambda;V_+)\to V_+.$$
Since the decompositions of $\Hh_{\C}$ and $E_\Lambda$ are orthogonal, we have
$$\mathcal L_+(z)\mathcal L_+(z)^*=\big(\cF(z)\cF(z)^*\big)|_{V_+}.$$
Hence, by \eqref{eq:matrixcorona}, we obtain
$$\delta^2\Id_{V_+}\leq\mathcal L_+(z)\mathcal L_+(z)^*\leq\Id_{V_+},\qquad z\in\D.$$
By the definition of $P_+$, we have $|P_+1|=1/\sqrt{2}$. Applying \cite[Theorem 0.1]{TW} with $p=\infty$, $r=2$ and lower bound $\delta_0^2$, we obtain $U\in H^\infty(\D;\ell^2(\Lambda;V_+))$ such that
$$\mathcal L_+(z)U(z)=P_+1,\qquad \norm{U}_\infty\leq\frac{K_{\Hh}(\delta)}{\sqrt{2}}|P_+1|=\frac{K_{\Hh}(\delta)}{2},$$
where $K_{\Hh}(\delta)$ is as in Theorem~\ref{cor:H}.

Set $G(z)=U(z)+\tau U(\bar z)$. By \eqref{eq:scalar}, we have
$$\cF(z)G(z)=P_+1+\tau(P_+1)=P_+1+P_-1=1.$$
Since $\tau G(\bar z)=G(z)$ and $G$ is holomorphic, each component $G_j$ is a holomorphic stem function. Set $g_j=\mathcal I(G_j)$, $j\in\Lambda$. Since $U(z)\in\ell^2(\Lambda;V_+)$ and $\tau U(\bar z)\in\ell^2(\Lambda;V_-)$, we have
$$\norm{G(z)}_{E_\Lambda}^2=\norm{U(z)}_{E_\Lambda}^2+\norm{U(\bar z)}_{E_\Lambda}^2\leq2\norm{U}_\infty^2.$$
Thus, by \eqref{eq:familynorm}, we obtain
$$\norm{g}_{\infty,2}\leq\sqrt{2}\norm{G}_\infty\leq2\norm{U}_\infty\leq K_{\Hh}(\delta).$$
By Lemma~\ref{lem:hol}, it follows that (ii) holds with the required estimate.

\textit{(ii) $\Rightarrow$ (iii).} Let $g$ be a solution in (ii) and $h\in H^\infty(\B_{\Hh})$. By the quaternionic slice product formula and \eqref{eq:normmultiplicativity}, we have
$$|(g_j\cdot h)(x)|\leq|g_j(x)|\norm{h}_\infty,\qquad x\in\B_{\Hh},\quad j\in\Lambda.$$
Hence
\begin{equation}\label{eq:quaternionic-multiplier}
\norm{(g_j\cdot h)_{j\in\Lambda}}_{\infty,2}\leq\norm{g}_{\infty,2}\norm{h}_\infty.
\end{equation}
By associativity, Lemma~\ref{lem:hol} and \eqref{eq:mulbound}, we have
$$\sum_{j\in\Lambda}f_j\cdot(g_j\cdot h)=\bigg(\sum_{j\in\Lambda}f_j\cdot g_j\bigg)\cdot h=h.$$
For the solution $g$ constructed in (i) $\Rightarrow$ (ii), by \eqref{eq:quaternionic-multiplier}, we have
$$\norm{(g_j\cdot h)_{j\in\Lambda}}_{\infty,2}\leq K_{\Hh}(\delta)\norm{h}_\infty.$$
This proves (iii) with the required estimate.

\textit{(iii) $\Rightarrow$ (i).}   By Theorem~\ref{thm:main} and Remark~\ref{rem:usual-corona}, there exists $0<\delta<1$ such that
$$\sum_{j\in\Lambda}|f_j(x)|^2\geq\delta^2,\qquad x\in\B_{\Hh}.$$
Since $\norm{f}_{\infty,2}\leq1$, it follows that (i) holds. The proof is complete.
\end{proof}

\section{Failure of the usual corona condition over octonions}
To prove Theorem~\ref{thm:counterexample}, we first establish a necessary condition for the solvability of the B\'ezout equation $f_1\cdot g_1+f_2\cdot g_2=h$.

Let $f_r=\mathcal I(F_r)$, $r=1,2$, and $h=\mathcal I(H)$ be slice regular on $\B_{\Oa}$. If $f_1\cdot g_1+f_2\cdot g_2=h$ with $g_r=\mathcal I(G_r)\in\SR(\B_{\Oa})$, then $F_1G_1+F_2G_2=H$. Hence, for $z\in\D$ and $\xi\in\Oa_{\C}$, we have
$$\langle H(z),\xi\rangle=\sum_{r=1}^2\langle G_r(z),L_{F_r(z)}^*\xi\rangle.$$
In particular,
\begin{equation}\label{eq:orthogonality}
L_{F_1(z)}^*\xi=L_{F_2(z)}^*\xi=0
\quad\Longrightarrow\quad
\langle H(z),\xi\rangle=0.
\end{equation}

\begin{proof}[Proof of Theorem~\ref{thm:counterexample}]
\textit{Step 1.} We construct two polynomials satisfying \eqref{eq:usual}.
Fix $0<t<1$ and choose $J\in\Sph_{\Hh}$ with $J\perp j$.
Set
\begin{equation}\label{eq:oct-pair}
p_1(x)=x+tj,\qquad p_2(x)=(x+tJ)\ell,\qquad f_r(x)=\frac{p_r(x)}{\sqrt{2}(1+t)},\quad r=1,2.
\end{equation}
By \eqref{eq:normmultiplicativity}, we have $|p_2(x)|=|x+tJ|$. Since $j\perp J$, it follows that
$$|p_1(x)|^2+|p_2(x)|^2=|x+tj|^2+|x+tJ|^2=2\big|x+\tfrac{t}{2}(j+J)\big|^2+t^2.$$
Moreover, $|p_r(x)|\leq1+t$ for $x\in\B_{\Oa}, r=1,2$. Thus \eqref{eq:usual} holds with $\delta=t/(\sqrt{2}(1+t))$.

\textit{Step 2.} We show that the B\'ezout equation with $h=1$ has no solution in $\SR(\B_{\Oa})$. At $z=\ii t$, the stem functions of $p_1,p_2$ take the values $t(j+\ii)$ and $t(J+\ii)\ell$, respectively. In the associative subalgebra $\Hh_{\C}$ of $\Oa_{\C}$, set
$$\xi=(1+\ii j)(1+\ii J)=1-jJ+\ii(j+J).$$
By associativity and $j^2=J^2=-1$, we have $j\xi=\xi J=-\ii\xi$. By the complex-bilinear extension of \eqref{eq:CD} and $\xi J=-\ii\xi$, we have
$$(J\ell)\xi=(J\bar\xi)\ell=-\overline{\xi J}\ell=\ii\bar\xi\ell=\ii(\ell\xi).$$
By \eqref{eq:Lpolar}, we have
$$L_{j+\ii}^*\xi=-j\xi-\ii\xi=0,\qquad L_{(J+\ii)\ell}^*\xi=-(J\ell)\xi+\ii(\ell\xi)=0.$$
Thus, for the stem functions $F_1,F_2$ of $f_1,f_2$ in \eqref{eq:oct-pair}, we have
$$L_{F_1(\ii t)}^*\xi=L_{F_2(\ii t)}^*\xi=0.$$
Since $j\perp J$, we have $\langle 1,\xi\rangle=1$, which contradicts \eqref{eq:orthogonality} with $H=1$. The proof is complete.
\end{proof}

\begin{remark}\label{rem:octonionic-one}
Over $\Oa$, solvability of \eqref{eq:bezout} for $h=1$ does not imply solvability for every constant. Fix $0<t<1$ and set $f_1(x)=x+ti$ and $f_2(x)=xj-tk$. Let $F_r$ be the stem function inducing $f_r$, $r=1,2$. By the definition of the slice product, we have
$$f_1\cdot\frac{-i}{2t}+f_2\cdot\frac{k}{2t}=1.$$

For $h=\ell$, however, there is no solution with $g_1,g_2\in\SR(\B_{\Oa})$. Indeed, $F_1(\ii t)=t(i+\ii)$ and $F_2(\ii t)=t(-k+\ii j)$. Set $\xi=(1+\ii i)\ell$. By the complex-bilinear extension of \eqref{eq:CD}, we have
$$i\xi=-\ii\xi,\qquad k\xi+\ii(j\xi)=\big((1+\ii i)(k+\ii j)\big)\ell=0.$$
It follows from \eqref{eq:Lpolar} that
$$L_{F_1(\ii t)}^*\xi=L_{F_2(\ii t)}^*\xi=0.$$
Since $\langle\ell,\xi\rangle=1$, this contradicts \eqref{eq:orthogonality} with $H=\ell$.

Moreover, since $f_2(x)=(x-ti)j$, by \eqref{eq:normmultiplicativity}, we have
$$|f_1(x)|^2+|f_2(x)|^2=|x+ti|^2+|x-ti|^2=2(|x|^2+t^2).$$
Dividing $f_1,f_2$ by $\sqrt{2(1+t^2)}$ yields \eqref{eq:usual} with $\delta=t/\sqrt{1+t^2}$ and does not affect the solvability of \eqref{eq:bezout} for any $h$.
\end{remark}

\begin{remark}\label{rem:finite-tests}
For $\Aa\in\{\C,\Hh\}$, by Remark~\ref{rem:usual-corona}, either lower bound in Theorem~\ref{thm:main} holds for all $a\in\partial\B$ if and only if it holds for some $a\in\partial\B$.

For $\Aa=\Oa$, no fixed finite set of unit constants suffices, even for two polynomials of degree one. In fact, for every nonempty finite set $E\subset\partial\B$, the polynomials in \eqref{eq:oct-pair} can be chosen so that both sums in Theorem~\ref{thm:main}\textup{(i)} and \textup{(ii)} are bounded below by a common constant $c_E^2>0$ on $\B\times E$ and bounded above by $1$ on $\B\times\partial\B$. Each sum nevertheless vanishes at some point of $\B\times\partial\B$.

To see this, fix $0<t<1$ and let $J$ vary on the unit circle in $\operatorname{span}_{\R}\{i,k\}$. By \eqref{eq:seriesproduct}, for $a\in\partial\B$ and $|x|\leq1$, we have
\begin{align*}
(a\cdot p_1)(x)&=xa+taj, & (a\cdot p_2)(x)&=x(a\ell)+ta(J\ell),\\
(p_1\cdot a)(x)&=xa+tja, & (p_2\cdot a)(x)&=x(\ell a)+t(J\ell)a.
\end{align*}
By alternativity, the equations $xa=-taj$ and $xa=-tja$ have unique solutions $x=-taj\bar a$ and $x=-tj$, respectively. Both solutions have modulus $t$ and are independent of $J$. Since the maps $J\mapsto a(J\ell)$ and $J\mapsto(J\ell)a$ are injective, each of the systems
$$xa=-taj,\qquad x(a\ell)=-ta(J\ell),$$
and
$$xa=-tja,\qquad x(\ell a)=-t(J\ell)a$$
has a solution $(x,J)$ for at most one value of $J$.
 Thus each $a\in E$ excludes at most two values of $J$. Choose $J$ outside these finitely many values. Then
$$\sum_{r=1}^2|(a\cdot f_r)(x)|^2>0,\qquad \sum_{r=1}^2|(f_r\cdot a)(x)|^2>0$$
on the compact set $\overline{\B}\times E$. Hence both sums have a common positive lower bound there. Since $|(a\cdot p_r)(x)|\leq1+t$ and $|(p_r\cdot a)(x)|\leq1+t$ for $x\in\overline{\B}$, $a\in\partial\B$ and $r=1,2$, by \eqref{eq:oct-pair}, we have
$$\sum_{r=1}^2|(a\cdot f_r)(x)|^2\leq1,\qquad \sum_{r=1}^2|(f_r\cdot a)(x)|^2\leq1.$$

Step~2 of the proof of Theorem~\ref{thm:counterexample} gives a nonzero vector in the kernel of $\cF(\ii t)^*$. Thus, by \eqref{eq:constant} and \eqref{eq:min}, we have
$$\min_{\substack{a\in\partial\B\\I\in\Sph_{\Oa}}}\sum_{r=1}^2|(a\cdot f_r)(tI)|^2=\lammin(\cF(\ii t)\cF(\ii t)^*)=\min_{\substack{a\in\partial\B\\I\in\Sph_{\Oa}}}\sum_{r=1}^2|(f_r\cdot a)(tI)|^2=0.$$

Now let $f$ be as in Theorem~\ref{thm:main} and write $f_j=\mathcal I(F_j)$, $j\in\Lambda$. Set
$$S_a(x)=\sum_{j\in\Lambda}|(a\cdot f_j)(x)|^2\quad\text{or}\quad S_a(x)=\sum_{j\in\Lambda}|(f_j\cdot a)(x)|^2.$$
For fixed $x=\alpha+\beta I\in\B$, the maps
$$a\mapsto\big((a\cdot f_j)(x)\big)_{j\in\Lambda},\qquad a\mapsto\big((f_j\cdot a)(x)\big)_{j\in\Lambda}$$
are $\R$-linear.
By \eqref{eq:constant} and \eqref{eq:familynorm}, for $a\in\Aa$, we have
$$\sqrt{S_a(x)}\leq\sqrt{2}|a|\bigg(\sum_{j\in\Lambda}|F_j(\alpha+\ii\beta)|^2\bigg)^{1/2}\leq\sqrt{2}|a|\norm{f}_{\infty,2}.$$
By the reverse triangle inequality, we obtain
$$\big|\sqrt{S_a(x)}-\sqrt{S_b(x)}\big|\leq\sqrt{S_{a-b}(x)}\leq\sqrt{2}\norm{f}_{\infty,2}|a-b|,\qquad a,b\in\partial\B.$$
Consequently, for $\delta>0$, if $S_a(x)\geq\delta^2$ for all $(x,a)\in\B\times D$, where $D$ is a dense subset of $\partial\B$, then
$$S_a(x)\geq\delta^2,\qquad x\in\B,\quad a\in\partial\B.$$
Moreover, suppose that $\norm{f}_{\infty,2}\leq M$ and $S_a(x)\geq\delta^2$ for all $(x,a)\in\B\times E$, where $E$ is an $\varepsilon$-net of $\partial\B$ with $\sqrt{2}M\varepsilon<\delta$. For each $a\in\partial\B$, choose $b\in E$ such that $|a-b|\leq\varepsilon$. Then we have
$$\sqrt{S_a(x)}\geq\sqrt{S_b(x)}-\sqrt{2}M|a-b|\geq\delta-\sqrt{2}M\varepsilon.$$
Consequently,
$$S_a(x)\geq(\delta-\sqrt{2}M\varepsilon)^2,\qquad x\in\B,\quad a\in\partial\B.$$
Thus the corresponding lower bound in Theorem~\ref{thm:main} holds.
\end{remark}
\medskip
\noindent\textbf{Declaration of AI}\par\nobreak
\noindent During the preparation of this manuscript, the author used ChatGPT (GPT-6.2) to assist with checking the proofs and revising the manuscript. In particular, ChatGPT assisted with the calculations for the example  in Remark~\ref{rem:finite-tests}. The author conducted the mathematical research and obtained the main results. The author takes full responsibility for the content of the manuscript.

\medskip
\noindent\textbf{Zhenghua Xu}\\
School of Mathematics, Hefei University of Technology, Hefei, 230601, P.R. China\\
\emph{E-mail address:} zhxu@hfut.edu.cn
\end{document}